\documentclass[12pt]{article}
\usepackage{amssymb}
\usepackage{amsfonts}
\usepackage{amsmath}

\newtheorem{theorem}{Theorem}

\newtheorem{definition}[theorem]{Definition}

\newtheorem{lemma}[theorem]{Lemma}

\newtheorem{remark}[theorem]{Remark}
\newenvironment{proof}[1][Proof]{\noindent\textbf{#1.} }{\ \rule{0.5em}{0.5em}}

\newcommand{\BibTeX}{{\rm B\kern-.05em{\sc
          i\kern-.025emb}\kern-.08em\TeX}}

\newcommand{\lbl}[1]{\label{#1}}

\newcommand\ee{\end{equation}}
\newcommand\bes{\begin{eqnarray}}
\newcommand\ees{\end{eqnarray}}
\newcommand\bess{\begin{eqnarray*}}
\newcommand\eess{\end{eqnarray*}}

\numberwithin{equation}{section}
\begin{document}

\title{Well-posedness problem of anisotropic ultra-parabolic equations}
\date{}
\author{Huashui Zhan\thanks{E-mail address: huashuizhan@163.com (H. Zhan)}
\\
{\footnotesize {School of Mathematics and Statistics, Xiamen University of
Technology, Xiamen 361024, China} }
}
\maketitle

\begin{abstract}
This paper investigates the well-posedness problem for anisotropic ultra-parabolic equations with nonlinear lower-order terms, characterized by strong degeneracy due to varying nonlinear diffusion exponents $p_i$ in different spatial directions. To handle the degeneracy and enhance applicability to real-world models-particularly in edge-preserving image smoothing and virus diffusion in anisotropic biological tissues-we introduce a partial boundary value condition applied only on a subset $\Sigma_1$ of $\partial\Omega$. By generalizing the classical trace to a weaker sense, we establish existence and stability results for solutions under this partial boundary condition. The weak solution's behavior is analyzed rigorously using a weak-characteristic function approach, and explicit criteria for solution stability are derived. Furthermore, when the nonlinear term is purely a source, a finite-time blow-up criterion is established for the $L^{\infty}$-norm of solutions, revealing distinctive blow-up patterns inherent to anisotropic ultra-parabolic equations. The work not only advances the theoretical understanding of anisotropic parabolic systems but also offers potential theoretical guidance for applications in medical image processing, seismic data enhancement, and anisotropic diffusion in biological systems.
\\
{\bf Keywords:}
 Anisotropic ultra-parabolic equation; partial boundary value condition; trace, blow-up criterion.
\\
{\bf 2010 MSC:}  35B35; 35G31; 35K55.
\end{abstract}

\section{Introduction}
\setlength{\baselineskip}{16pt}{\setlength\arraycolsep{2pt}} \noindent

The anisotropic parabolic equation with the form
\begin{equation}\label{eq1.001}
u_{t}=\sum_{i=1}^N\frac{\partial }{\partial x_i}\left(|u_{x_i}|^{p_i-2}u_{x_i}\right)+f(x,,t,u,\nabla u), \ (x,t)\in Q_T,
\end{equation}
 plays an important role in mathematical modelling of various physical processes, such as flows of incompressible turbulent fluids, gases in pipes,filtration in glaciology  and earth's crust, one can refer to \cite{p1,p2,p3,R}.  Here $p_i>1$ is a constant, $\Omega$ is a bounded domain with a piece wisely smooth boundary $\partial \Omega$.
 Below are key application areas and their corresponding parabolic systems.

1. Medical Image Smoothing and Edge Preservation

Anisotropic diffusion is extensively applied in medical imaging to enhance image quality while preserving edges (e.g., tumor boundaries, blood vessels). The Perona-Malik model \cite{PM} is a classic example:
\begin{equation*}
\frac{\partial I}{\partial t} =   \sum_{i=1}^N\frac{\partial }{\partial x_i}\left( g_i(|\nabla I|) I_{x_i} \right)
\end{equation*}
where $I$ is the image intensity, $g_i(|\nabla I|)$ is a diffusion coefficient function that reduces smoothing near edges.
 A stabilized variant using the Lattice Boltzmann Method (LBM) has been proposed for medical images, ensuring numerical stability when the relaxation parameter $\tau \in [1, 2)$ \cite{CY}.  In particular, it can be as
$$
 g_i(|\nabla I|)=|\nabla u|^{p_i-2}.
 $$

2. Seismic Data Processing

In geophysics, anisotropic diffusion helps improve seismic image quality while preserving fault lines and geological boundaries. The model incorporates structure tensors to guide diffusion along geological layers:
\[
\frac{\partial u}{\partial t} = \text{div} \left( D \nabla u \right)
\]
where $D$ is a diffusion tensor aligned with local seismic reflectors. This method significantly enhances signal-to-noise ratio without blurring discontinuities \cite{LPG}.

3. Edge-Preserving Image Smoothing

A linearized anisotropic diffusion model for general image processing adjusts diffusion coefficients and orientations simultaneously:
\[
\frac{\partial u}{\partial t} = \sum_{i=1}^N\frac{\partial }{\partial x_i}\left( c(x,y,t) u_{x_i} \right)
\]
where $c(x,y,t)$ is spatially and temporally adaptive. The Additive Operator Splitting (AOS) scheme is used for efficient numerical implementation \cite{WRV}.

4. Fluid Dynamics and Transport Phenomena

In fluid mechanics, anisotropic diffusion models describe pollutant dispersion or heat transfer in non-uniform media (e.g., porous materials, stratified flows):
\[
\frac{\partial C}{\partial t} = \nabla \cdot \left( \mathbf{K} \nabla C \right)
\]
where $C$ is concentration or temperature, and $\mathbf{K}$ is an anisotropic diffusivity tensor. This appears in groundwater contamination studies and atmospheric dispersion modeling \cite{LF}.

 5. Virus Diffusion in Biological Tissues

Viral diffusion in structured biological tissues (e.g., neuronal networks, muscle fibers) exhibits strong anisotropy due to the directional organization of extracellular matrices and cellular architectures. For example, in neuronal tissues, viruses (e.g., HSV-1, rabies) propagate faster along axonal pathways due to aligned microtubules and reduced extracellular barriers perpendicular to fibers, and the corresponding diffusion tensor imaging (DT1)-based models is
\[
\frac{\partial V}{\partial t} = \nabla \cdot \left( D_f \nabla V \right) - \lambda V.
\]
Here, $D_f$ is a fiber-aligned diffusivity tensor, and $\lambda$ represents viral decay \cite{Ha,Sa}.

If $p_i\equiv p$, equation (\ref{eq1.001}) is called as the orthotropic $p-$Laplace.  Since the principal part of equation (\ref{eq1.001}) evolves in a way dictated only by the growth in the $i-$th direction, it must haves different behavior from the classic $p-$Laplace. Certainly, in different perspectives, $f(x,t,u,\nabla u)$ has a different physical background and may be imposed some special limitations. Even in the stationary case and $f=0$, a reasonable regularity theory
for such equations requires a bound on the sparseness of the powers $p_i$. For the different $f(x,t,u,\nabla u)$, sufficient conditions for local boundedness
are found in \cite{BMS,DGV,FS}, but counterexamples to boundedness are given in the seminal papers \cite{G,H,M}.

Regarding the parabolic degenerate (or singular) case of (\ref{eq1.001}), much less is known. Some $L^{\infty}$-theory has been developed in \cite{p1,DT,YL}. Indeed, the regularity theory going from linear to degenerate/singular equations in the parabolic framework is much more subtle than in the elliptic one \cite{DMV}. In recent years, the author has been interested in the well-posedness problem of a generalized equation from (\ref{eq1.001})
\begin{equation}\label{eq1.002}
u_{t}=\sum_{i=1}^N\frac{\partial }{\partial x_i}\left(a_i(x)|u_{x_i}|^{p_i-2}u_{x_i}\right)+f(x,,t,u,\nabla u), \ (x,t)\in Q_T,
\end{equation}
where $a_i(x)$ satisfies
\begin{equation}\label{eq1.003}
a_i(x)>0, x\in \Omega,\ a_i(x)=0, x\in \partial \Omega.
\end{equation}
Since $a_i(x)$ satisfies (\ref{eq1.003}), the weak solutions for equation (\ref{eq1.002}) may have the same properties as that of the anisotropic parabolic equation (\ref{eq1.001}) in the interior of $\Omega$, but it may have the different boundary value conditions and the boundary behavior. In our recent works \cite{p5}-\cite{p7}, under different limitations on the nonlinear lower-order derivative term, the existence of weak (local or global) solutions were proved when
\begin{equation}\label{eq1.004}
\int_{\Omega}a_i(x)^{-\frac{1}{p_i-1}}dx<\infty,\ i=1,2,\cdots, N,
\end{equation}
and the stability of weak solutions were studied under different partial boundary value conditions.

While the condition (\ref{eq1.004}) ensures the integrability of the coefficients $a_i(x)$ and allows for the analysis of weak solutions to equation (\ref{eq1.001}) in the interior of the domain $\Omega$,  it leads to a significant distinction in the boundary behavior. Specifically, for the generalized equation (\ref{eq1.002}) where $a_i(x)$ vanishes on the boundary as per (\ref{eq1.003}), the weak solutions may satisfy different boundary value conditions compared to the standard anisotropic parabolic equation  (\ref{eq1.001}). This difference necessitates a more refined treatment of the boundary, particularly when the diffusion is strongly degenerate. To address this complexity and extend the analysis to equations where the principal part evolves only in selected spatial directions, for some special cases of nonlinear term $f(x,t,u,\nabla u)$, we now consider the following ultra-parabolic equation:
\begin{equation}\label{eq1.00}
u_{t}=\sum_{r=1}^k\frac{\partial }{\partial x_{i_r}}\left(a_{i_r}(x)|u_{x_{i_r}}|^{p_{i_r}-2}u_{x_{i_r}}\right)+
f(x,,t,u,\nabla u), \ (x,t)\in Q_T=\Omega\times (0,T),
\end{equation}
with the initial value condition
\begin{equation}\label{eq1.2}
u(x,0)=u_{0}(x), \ x\in \Omega,
\end{equation}
 and the partial boundary value condition
\begin{equation}\label{eq1.3}
u(x,t)=0, (x,t)\in \Sigma_1\times (0,T),
\end{equation}
where $\Sigma_1$ is a relatively open subset of $\partial \Omega$, and it is specified later. Here and the after, $\{i_1, i_2, \cdots, i_k, j_1, j_2, \cdots, j_l\}$ is a permutation of $\{1, 2, \cdots, N\}$, $k+l=N$, $k>0,l>0$. Compared with Equation (\ref{eq1.003}), the principal part of equation (\ref{eq1.00}) only evolves in a way dictated only by the growth in the $i_{r}-$th direction, $r=1,2,\cdots, N$, and there is few references on the well-posedness problem of equation (\ref{eq1.00}) can be found to this date. Due to the excessive generality of the nonlinear term $f$ in equation (\ref{eq1.2}), this paper only investigates two important cases among them, the details are given in next section.

The remainder of this paper is structured as following: In Section 2, we first generalize the classical trace to a weaker sense, then we give the related basic concepts and the main results of this paper. In Section 3, we consider the existence of global solution.
 Sections 4 is devoted to the stability of weak solutions under
 the proposed partial boundary condition. In Section 5, we study the blow-up of the local solution and prove Theorem \ref{thm4-1}. At the end of this paper, we give a simple conclusion.

\section{The generalization of trace and the well-posedness}

This paper will study the properties of solutions to two classes of equations with form (\ref{eq1.00}).

i) Firstly, we assume that $f(x,t,u,\nabla u)=\sum_{i=1}^{N}\frac{\partial b_{i}(u,x,t)}{\partial x_i}+c(x,t)u$, i.e. Equation (\ref{eq1.00}) has the form
\begin{equation}\label{eq1.1}
u_{t}=\sum_{r=1}^k\frac{\partial }{\partial x_{i_r}}\left(a_{i_r}(x)|u_{x_{i_r}}|^{p_{i_r}-2}u_{x_{i_r}}\right)
+\sum_{i=1}^{N}\frac{\partial b_{i}(u,x,t)}{\partial x_i}+c(x,t)u, \ (x,t)\in Q_T,
\end{equation}
where $b_i\in C^1(\mathbb{R}\times \overline{Q}_T)$, $c(x,t)$ is a continuous function, and $0\leq a_{i_r}(x)\in C(\overline{\Omega})$, including the simplest case is that $a_{i_r}\equiv 1$,  $r\in \{1, 2, \cdots, k\}$, and the most complicate case:
\begin{equation}\label{eq1.005}
\int_{\Omega}a_{i_r}(x)^{-\frac{1}{p_{i_r}-1}}dx=\infty.
\end{equation}

We set
$$
\Sigma_2=\partial\Omega\setminus\Sigma_1,
$$
and let
$$
p_0=\min\{p_1, p_2, \cdots, p_{N-1}, p_N\}>1,
$$
$$
p^0=\max\{p_1, p_2, \cdots, p_{N-1}, p_N\}.
$$

Inspired by \cite{zf}, for a bounded domain $\Omega\subset\mathbb{R}^N$, if a nonnegative continuous function $\phi(x)$ satisfies
$$
\phi(x)>0,\ x\in \Omega\ \text{and} \ \phi(x)=0,\ x\in \partial \Omega,
$$
$$
\phi_{x_{i_r}}(x),\ r=1,2,\cdots, k
$$
are continuous and
\begin{equation}\label{eq1.41}
\frac{|\phi_{x_{i_r}}(x)|^{p_{i_r}}}{[\phi(x)]^{p_{i_r}-1}}\leq c,\ \ r=1,2,\cdots, k
\end{equation}
are bounded, then we call $\phi(x)$ as a weak characteristic function of $\Omega$.

\begin{definition}\lbl{def1}\, A function $u(x,t)$ is said to be a weak solution of equation (\ref{eq1.1}) with the initial value (\ref{eq1.2}),
if $u \in L^{\infty }({Q_T})\bigcap L^2(Q_T)$,
\begin{equation}\label{eq1.42}
{a_{i_r}(x)}\left|u_{x_{i_r}} \right|^{p_{i_r}} \in {L^1}({Q_T}),\ \ r=1,2,\cdots, k
\end{equation}
\begin{equation}\label{eq1.5}
\ u_{t}\in L^{{p^0}'}\left(0,T;W^{-1,{p^0}'}(\Omega)\right),
\end{equation}
where  ${p^0}'=\frac{p^0}{p^0-1}$,  and for any function $\varphi  \in C_0^1(Q_T)$, there is
\begin{equation}\label{eq1.6}
\begin{split}
 &<u_{t},\varphi>+\sum_{r=1}^{k}\iint_{Q_T}a_{i_r}(x)\left| u_{x_{i_r}} \right|^{p_{i_r} - 2}u_{x_{i_r}} \varphi_{x_{i_r}} +\sum_{i=1}^{N}\iint_{Q_T} b_{i}(u,x,t) \varphi_{x_i}dxdt
 \\
 =& \iint_{Q_T}c(x,t)u\varphi dxdt.
 \end{split}
\end{equation}
The initial value (\ref{eq1.2}) is true in the sense of
\begin{equation}\label{eq1.60}
\lim_{t\rightarrow 0}\int_{\Omega}|u(x,t)-u_0(x)|\varphi (x)dx=0, \forall \varphi(x)\in C_0^{\infty}(\Omega).
\end{equation}
\end{definition}

From the Definition \ref{def1}, the property (\ref{eq1.42}), even if there is
 \begin{equation}\label{eq1.006}
\int_{\Omega}a_{i_r}(x)^{-\frac{1}{p_{i_r}-1}}dx<\infty, \ r=1,2,\cdots, k,
\end{equation}
 is not enough to ensure that one can define the trace of $u$ in the usual Dirichlet sense (the explanation will be given below). Making a clarification of the boundary value condition (\ref{eq1.3}) is the primary objective of this paper.

 For any given a weak characteristic function $\phi(x)$ defined above, we denote that
$$
\Omega_{\eta}=\{x\in \Omega: \phi(x)>\eta\},
$$
\begin{equation}\label{eq1.4}
\Sigma_1=\left\{x\in \partial \Omega: \sum_{r=1}^k\frac{|\phi_{x_{i_r}}(x)|^{p_{i_r}}}{[\phi(x)]^{p_{i_r}-1}}\neq 0,\ \right\},\ \Sigma_2=\partial\Omega/\Sigma_1,
\end{equation}
and
$$
\Omega_{\eta1}=\{x\in\Omega\setminus \Omega_{\eta}:\text{dist}(x, \Sigma_2)>\text{dist}(x, \Sigma_1)\},
$$
$$
\Omega_{\eta2}=\{x\in\Omega\setminus \Omega_{\eta}:\text{dist}(x, \Sigma_2)\leq \text{dist}(x, \Sigma_1)\}.
$$

Let us give a definition of trace related to a weak characteristic function.

\begin{definition}\lbl{def101}\, For a $f(x)\in L^1(\Omega)\bigcap L^{\infty}(\Omega)$, the trace
$$
f(x)=0,\ x\in\partial\Omega
$$
if and only if
\begin{equation}\label{eq1.70}
\text{ess}\sup\lim_{\eta\rightarrow
0}\frac{1}{\eta}\int_{\Omega/\Omega_{\eta}}f(x)dx=0,
\end{equation}
where $\text{ess}\sup\lim$ represents essential supremum limit. Moreover, we define
that
$$
f(x)=0,\ x\in\Sigma_1\subset\partial\Omega
$$
if and only if
\begin{equation}\label{eq1.7}
\text{ess}\sup\lim_{\eta\rightarrow
0}\frac{1}{\eta}\int_{\Omega_{\eta 1}}f(x)dx=0.
\end{equation}
\end{definition}

It is obviously, if $f(x)$ is a continuous function on $\overline{\Omega}$ and $f(x)=0,x\in\partial\Omega$, the equality (\ref{eq1.70}) is clearly. Based on this generalization of the trace, we can impose the boundary value condition in a weaker sense as following:

\begin{definition}\lbl{def2}\, The function $u(x,t)$ is said to be a weak solution of equation (\ref{eq1.1})
with the initial-boundary conditions (\ref{eq1.2}) and (\ref{eq1.3}), if $u(x,t)$ satisfies Definition \ref{def1}
and the partial boundary value condition (\ref{eq1.3}) is satisfied in the sense of (\ref{eq1.7}).
\end{definition}

\begin{remark}\label{rem1} The explicit form of the partial boundary $\Sigma_1$ in (\ref{eq1.3}) is similar as that in \cite{zf}.  But in \cite{zf} $a_i(x)$ satisfies (\ref{eq1.004}) and
\begin{equation}\label{eq1.710}
\int_{\Omega}a_i(x)|u_{x_i}|^{p_i}dx<\infty,\ i=1,2,\cdots, N.
\end{equation}
 From (\ref{eq1.710}), one can deduce that
\begin{equation}\label{eq1.71}
\int_{\Omega}|u_{x_i}|dx<\infty,\ i=1,2,\cdots, N
\end{equation}
and so the boundary value condition can be defined as the usual Dirichlet sense.
\end{remark}

\begin{remark}\label{rem2} For a global solution it means that Definition \ref{def1}\ref{def2} is true for any given $T>0$. Otherwise, if Definition \ref{def1}\ref{def2} is true only for some $t\in [0,T_0]$, $T_0>0$, then the corresponding weak solution is called as a local solution.
\end{remark}

The proof of (\ref{eq1.71}) can be found in \cite[Lemma 3.2]{Z6}. But in our paper, even if there is (\ref{eq1.006}) above,  we only can deduce that
 one can deduce that
\begin{equation}\label{eq1.712}
\int_{\Omega}|u_{x_{i_r}}|dx<\infty,\ r=1,2,\cdots, k.
\end{equation}
Such a conclusion is much weaker than that
$$
\int_{\Omega}|\nabla u|<\infty,
$$
it is not enough to ensure that one can define the trace of $u$ in the usual Dirichlet sense.

The first aim of this paper is to study the well-posedness problem for equation (\ref{eq1.1}) based on our Definition \ref{def1} and Definition \ref{def2}. We can obtain the following theorems.

\begin{theorem}\lbl{thm1.3}\, Suppose that $b_{i}(u, x, t)$ is a $C^1$ function on $\mathbb{R}\times \overline{\Omega}\times [0,T]$, $c(x,t)\in C^1(\overline{Q}_T)$ and
$$
u_{0} \in L^{\infty}(\Omega),\ \, \left| \nabla u_{0} \right|^{p^0} \in L^{1}(\Omega).
$$
Then equation (\ref{eq1.1}) with the initial value (\ref{eq1.2}) has a global solution.
\end{theorem}

\begin{theorem}\lbl{thm1.4}\, Let $u(x,t)$ and $v(x,t)$ be two solutions of equation (\ref{eq1.1}) with the initial values
$u_0(x)$ and $v_0(x)$ respectively, with the same partial boundary value condition (\ref{eq1.3}) in the explicit formula (\ref{eq1.4}).
 Suppose that $\phi(x)$ is a general
characteristic function of $\Omega$ and $\Sigma_1$ is given by (\ref{eq1.4}).  If
\begin{equation}\label{eq1.8}
|b_{i_r}(u,x,t)-b_{i_r}(v,x,t)|\leq c a_{i_r}^{\frac{1}{p_{i_r}}}|u-v|,\ r=1,2, \cdots, k,
\end{equation}
then we have
\begin{equation}\label{eq1.9}
\int_{\Omega}|u(x,t)-v(x,t)|dx\leq c\int_{\Omega}|u_0(x)-v_0(x)|dx.
\end{equation}
\end{theorem}

Let us give an example which satisfies Theorem \ref{thm1.4}.  Consider a solution $u\in L^{\infty}(Q_T)$ arising from mathematics finance \cite{ABM1}
\begin{equation}\label{eq1.90}
\partial _{xx}u+u\partial _{y}u-\partial _{t}u =f(x,y,t,u)=c(x,y,t)u,
(x,y,t)\in Q_{T}=D\times (0,T),
\end{equation}
 where $D=\{(x,y)\in \mathbb{R}^2;: 0<x<1,0<y<1\}$. When
 $$
 f(x,y,t,u)=c(x,y,t)u
 $$
 comparing with equation (\ref{eq1.1}), we find $p_1=2$, $a_1=1$, $a_2=0$, $b_1=0, b_2=\frac{1}{2}u^2$. If we choose the weak characteristic function of $D$ as $\phi=x(1-x)y(1-y)$, then all assumptions of Theorem \ref{thm1.4} are satisfied and the partial boundary $\Sigma_1$ in (\ref{eq1.3}) has the explicit expression as
$$
\Sigma_1=\{(x,y)\in \partial D: x_1=0, x_1=1\}.
$$

Certainly, the general characteristic function
$\phi(x)$ is not unique, if one chooses a different weak characteristic function $\phi_1(x)$,
the corresponding partial boundary  $\Sigma_{\phi_1}$ might be different from $\Sigma_{\phi}$, and sometimes, it can be degenerate to empty set such as for the finance mathematics equation (\ref{eq1.90}), only if we choose another weak characteristic function $\phi_2(x)=x^2(1-x)^2y(1-y)$, then $\Sigma_1=\emptyset$. In other words, if  $\Sigma_1=\emptyset$ in Theorem \ref{thm1.4}, it implies that the stability of weak solutions can be true without any boundary value condition.
Moreover, when $b_{i_r}(u,x,t)$ does not satisfies (\ref{eq1.8}), and $a_{i_r}$ satisfies condition (\ref{eq1.4}), the stability of weak solutions to Equation (\ref{eq1.1}) may be proved in a similar way as that \cite[Theorem1.3]{zf}. In general case, if $b_{i_r}(u,x,t)$ does not satisfies (\ref{eq1.8})
the stability of weak solutions to equation (\ref{eq1.1}) remains open.

ii) Secondly, we assumed that $a_{i_r}=1$, $r=1,2,\cdots, k$, and $f(x,t,u,\nabla u)=f(u)$ only is a source term. Recall the evolutionary $p$-Laplacian equation with a source term
\begin{equation}\label{eq1.52}
u_{t} =\text{div}(|\nabla u|^{p-2}\nabla u)+f(u).
\end{equation}
If $f(u)=u^q$, the authors of \cite{LZ} showed that when $p>2$ and $1<q\leq p-1+\frac{p}{N}$, the solution of (\ref{eq1.52}) always blows up in finite time; while for $q > p-1+\frac{p}{N}$, the blow-up occurs if the initial data $u_0(x)$ is large enough. In the latter case there also exists global solution with small initial data. If the source term $u^q$ is replaced by $|u|^{\alpha}u$, some new results on global existence of solutions were established in \cite{LYL} by introducing a family of potential wells. Also, asymptotic behavior and finite
time blow-up of solutions were obtained in the case of subcritical initial energy and
critical initial energy, respectively in \cite{LYL}. For equation (\ref{eq1.52}), the blow-up phenomena of weak solutions had been investigated in \cite{LW8,p14} by added some restrictions on $f$ and the energy functional
\begin{equation*}
E(0):=\frac{1}{p}\int_{\Omega}|\nabla u_0|^pdx-\int_{\Omega}F(u_0)dx,
\end{equation*}
where $F(u)=\int_0^uf(s)dx$. Meanwhile, by imposing a new condition
 \begin{equation}\label{eq1.502}
 \alpha\int_0^uf(s)ds\leq uf(u)+\beta u^p+\gamma, \ u>0
\end{equation}
for some $\alpha, \beta, \gamma$ with $0 < \beta\leq\frac{(\alpha-p)\lambda_{1,p}}{p}$,  the blow-up phenomena of the solutions to equation (\ref{eq1.52}) had been studied by the concavity method  in \cite{CC}, where $\lambda_{1,p}$ is the first eigenvalue of $p$-Laplacian $\Delta_p$.

The second aim of this paper is to find a blow-up criterion of a special case of Equation (\ref{eq1.00}) as following
\begin{equation}\label{eq1.10}
u_{t}=\sum_{r=1}^k\frac{\partial }{\partial x_{i_r}}\left(|u_{x_{i_r}}|^{p_{i_r}-2}u_{x_{i_r}}\right)+f(u), \ (x,t)\in Q_T,
\end{equation}
which is imposed on the initial value condition
\begin{equation}\label{eq1.11}
u(x,0)=u_{0}(x), \ x\in \Omega,
\end{equation}
 and the Dirichlet boundary value condition
\begin{equation}\label{eq1.12}
u(x,t)=0, (x,t)\in \partial\Omega\times (0,T),
\end{equation}

By assuming that there is a $q$ with
 \begin{equation}\label{eq1.13}
 q\geq \overline{p_k},
  \end{equation}
where $\overline{p_k}$ is the partial harmonic mean defined as
 $$
\frac{1}{k}\sum_{r=1}^k\frac{1}{p_{i_r}}=\frac{1}{\overline{p_k}},
 $$
 $f(u)$ is an odd function, $f\geq 0$ on $\mathbb{R}^+$, and $F(u)/u^{q}$ is nondecreasing on $\mathbb{R}^+$, where $F(u)=\int_0^uf(s)ds$,
then we can show that the local solution may blow up in finite time. This conclusion elucidates the distinctive characteristics unique to anisotropic non-Newtonian fluid equations.

 The novelty of our paper is to investigate the blow-up solution demonstrating anisotropic characteristics. The local solution of Equation (\ref{eq1.10}) with the initial-boundary value (\ref{eq1.11})-(\ref{eq1.12}) can be defined similar as that Definition \ref{def1}\ref{def2} and Remark \ref{rem2} above. Moreover, we introduce the following

\begin{definition}\label{def2.40}
A solution blows up in $ L^{\infty} $ norm at time $T$ if the $ L^{\infty}$ norm of the solution tends to infinity as $t$ approaches $T$, i.e.,
$$
\lim_{t \to T}\| u(\cdot,t)\|_{\infty} \to \infty.
$$
\end{definition}

By denoting
$$F(u)=\int_0^uf(s)ds,$$
and assuming that

(H): Suppose $f(u)\in C^1(\mathbb{R})$ is an odd function, $f\geq 0$ on $\mathbb{R}^+$, and $F(u)/u^{q}$ is nondecreasing on $\mathbb{R}^+$, $q\geq \overline{p_k}$

\noindent we are able to prove the second theorem of this paper.

\begin{theorem}\label{thm4-1}
Let  $f(u)$ be an odd function satisfy assumption (H), $p_0>2$, the positive constant $r$ satisfies (\ref{eq1.13}).  If there is a constant $T>0$ such that $u_0\in W_0^{1,\vec{p}}(\Omega)\cap L^\infty(\Omega)$ satisfies
 \begin{equation}\label{eq4.6}
\int_\Omega F(u_0)dx> \sum_{r=1}^k\int_\Omega\frac{q}{p_{i_r}}|u_{0x_{i_r}}|^{p_{i_r}}dx+\frac{2(q-1)}{q}\frac{2}{T(q-2)^2}\int_\Omega u_0^2dx
\end{equation}
Then, there exists $t_1\in (0,T]$ such that
\begin{equation}\label{4.7}
\lim\limits_{t\to t_1}\|u(\cdot,t)\|_{L^\infty(\Omega)}=\infty,
\end{equation}
where $u$ is the local solution of (\ref{eq1.10})-(\ref{eq1.12}).
\end{theorem}

 Consider a solution $u\in L_{loc}^{\infty}(Q_T)$ of Equation (\ref{eq1.90}) which arise from mathematics finance, when
 $$
 f(x,y,t,u)=u^{r},\ r\geq 2,
 $$
 Theorem \ref{thm4-1} implies the local solution blows up in finite time. This conclusion improves upon the results established in prior studies \cite{Zhan10} and related works \cite{AP4,CPP4,Zhan9}.

\section{Existence of global solution}\noindent

The existence of weak solutions can be obtained by the parabolically regularized method. Let $u_{\varepsilon,0} \in C^\infty_{0}(\Omega)$, $\|u_{\varepsilon,0}\|_{L^{\infty}(\Omega)}\leq \|u_{0}\|_{L^{\infty}(\Omega)}$,
and $\left| \nabla u_{\varepsilon,0} \right|^{p^{0}}$  be uniformly convergent to $|\nabla u_0(x)|^{p^{0}}$ in ${L^1}(\Omega)$. Consider the approximate problem
\begin{equation}\label{eq2.1}
\begin{split}
&u_{\varepsilon t} - \varepsilon\text{div}\left(|\nabla u_{\varepsilon}|^{p^{0}-2}\nabla u_{\varepsilon} \right)
+\sum_{r=1}^{k}\left( a_{i_r}(x)\left|  {u_{\varepsilon x_{i_r}}} \right|^{p_{i_r} - 2}{u_{\varepsilon x_{i_r}}}\right)_{x_{i_r}} \\
& - \sum_{i = 1}^{N} \frac{\partial b_i(u_\varepsilon,x,t)}{\partial x_i}
 -c(x,t)u_{\varepsilon}=0,\ \, (x,t)\in {Q_T},
 \end{split}
\end{equation}
\begin{eqnarray}
&& u_{\varepsilon}(x,t) = 0,\ \ (x,t) \in \partial \Omega  \times (0,T), \label{eq2.2} \\
&& u_{\varepsilon}(x,0) = {u_{\varepsilon,0}}(x),\ \ x\in\Omega, \label{eq2.3}
\end{eqnarray}
Then this initial-boundary value problem has a unique  solution $u_{\varepsilon}\in L^{p^{0}}(0,T; W^{1,p^{0}}_0(\Omega))$ \cite{p22}.

\begin{proof}[Proof of Theorem \ref{thm1.3}]  First of all, by that $f(x,t,u,\nabla u)=\sum_{i=1}^{N}\frac{\partial b_{i}(u,x,t)}{\partial x_i}+c(x,t)u$,  we know that the initial-boundary value problem (\ref{eq2.1})-(\ref{eq2.3}) has a classical solution \cite{p22}, and by the maximum principle \cite{F1}, we have
\begin{equation}\label{eq2.4}
\left\| u_\varepsilon  \right\|_{L^\infty (Q_T)} \leqslant c.
\end{equation}

Secondly, we multiply both sides of equation (\ref{eq2.1}) by $u_\varepsilon$  and integrate it over $Q_t=\Omega\times[0,t]$, $t<T$, then
\begin{equation*}
\begin{split}
&\int_0^t\int_{\Omega}u_{\varepsilon}u_{\varepsilon t} dxdt=\frac{1}{2}\int_0^t\int_{\Omega}\frac{\partial u_{\varepsilon}^2}{\partial t}dxdt
\\
=&\frac{1}{2}\int_{\Omega}u_{\varepsilon}^2(x,t)dx-\frac{1}{2}\int_{\Omega}u_{\varepsilon}^2(x,0)dx
\end{split}
\end{equation*}
and
\begin{equation*}
\begin{split}
&\left|-\sum_{i = 1}^{N} \int_{\Omega}\frac{\partial b_i(u_\varepsilon,x,t)}{\partial x_i}u_{\varepsilon}dx\right|
=\left|\sum_{i = 1}^{N} \int_{\Omega}b_i(u_\varepsilon,x,t)\frac{\partial u_{\varepsilon} }{\partial x_i}dx\right|
\\
=&\left|\sum_{i = 1}^{N} \int_{\Omega}\frac{\partial}{\partial x_i}\int_0^{u_{\varepsilon}}b_i(s,x,t)dsdx-\sum_{i = 1}^{N} \int_{\Omega}\int_0^{u_{\varepsilon}}\frac{\partial}{\partial x_i}b_i(s,x,t)dsdx\right|
\\
=&\left|\sum_{i = 1}^{N} \int_{\Omega}\int_0^{u_{\varepsilon}}\frac{\partial}{\partial x_i}b_i(s,x,t)dsdx\right|
\\
\leq& c.
\end{split}
\end{equation*}
Thus,
\begin{equation}\label{eq2.005}
\frac{1}{2}\int_\Omega u_\varepsilon^2(x,t)dx+\varepsilon\iint_{{Q_t}}|\nabla u_\varepsilon|^{p^{0}}dxdt
+\sum_{r=1}^{k}\iint_{{Q_t}} a_{i_r}(x)|u_{\varepsilon x_{i_r}}|^{p_{i_r}}dxdt \leqslant c\iint_{{Q_t}}, \forall t<T,
\end{equation}
which implies
\begin{equation}\label{eq2.006}
\frac{1}{2}\int_\Omega u_\varepsilon^2(x,t)dx \leqslant c\iint_{{Q_t}}, \forall t<T,
\end{equation}
and the Gronwall inequality yields
\begin{equation}\label{eq2.007}
\int_\Omega u_\varepsilon^2(x,t)dx \leqslant c, \forall t<T.
\end{equation}
From inequalities (\ref{eq2.005})-(\ref{eq2.007}), we have
\begin{equation}\label{eq2.5}
\iint_{{Q_T}} a_{i_r}(x)|u_{\varepsilon x_{i_r}}|^{p_{i_r}}dxdt\leq c,
\end{equation}
and
\begin{equation}\label{eq2.6}
\varepsilon\iint_{Q_T}|\nabla u_\varepsilon|^{p^{0}}\leq c.
\end{equation}

Thirdly, for any $v\in L^{p^{0}}(0,T; W^{1,p^{0}}_0(\Omega))$ and $\|v\|_{L^{p^{0}}\left(0,T; W^{1,p^{0}}_0(\Omega)\right)}=1$,
by Young's inequality, we have
\begin{equation*}
\begin{split}
&\left|\iint_{Q_T}a_{i_r}(x)|u_{\varepsilon x_i}|^{p_{i_r}-2}u_{\varepsilon x_{i_r}}v_{x_{i_r}}dxdt\right|
\\
\leq& c\iint_{Q_T}a_{i_r}(x)\left(|u_{\varepsilon x_{i_r}}|^{p_{i_r}}+|v_{x_{i_r}}|^{p_{i_r}}\right)dxdt
\\
\leq& c\iint_{Q_T}a_{i_r}(x)\left(|u_{\varepsilon x_{i_r}}|^{p_{i_r}}+|v_{x_{i_r}}|^{p^0}+1\right)dxdt
\\
\leq& c\iint_{Q_T}a_{i_r}(x)|u_{\varepsilon x_{i_r}}|^{p_{i_r}}dxdt+c
\\
\leq& c,
\end{split}
\end{equation*}
and
\begin{equation*}
\begin{split}
|< u_{\varepsilon t}, v>|
&\leq c\left[\varepsilon\iint_{Q_T}|\nabla u_\varepsilon|^{p^{0}}dxdt+\sum_{r=1}^k\iint_{{Q_T}} a_{i_r}(x)|u_{\varepsilon x_{i_r}}|^{p_{i_r}}dxdt+1\right] \\
&\leq c,
\end{split}
\end{equation*}
from which we can deduce that
\begin{equation}\label{eq2.7}
 \| u_{\varepsilon t}\|_{L^{{p^0}'}(0,T;W^{-1,{{p^0}'}}(\Omega)}\leq c.
 \end{equation}

Moreover, for any  $\varphi\in C_0^1(\Omega)$, $0\leq\varphi\leq 1$, clearly, by (\ref{eq2.7}), we have
\begin{equation}\label{eq2.8}
 \| (\varphi u_{\varepsilon})_t\|_{L^{{p^0}'}(0,T;W^{-1,{{p^0}'}}(\Omega))}\leq c.
 \end{equation}

  Since that $s>\frac{N}{2}+1$ for a fixed $s$, there holds $H_0^s(\Omega)\hookrightarrow W^{1, p^{0}}(\Omega)$,
which implies that $W^{-1,{{p^0}'}}(\Omega)\hookrightarrow H^{-s}(\Omega)$. Then, we have
  \begin{equation}\label{eq2.9}
 \| (\varphi u_{\varepsilon})_t\|_{L^{{p^0}'}(0,T;H^{-s}(\Omega))}\leq c, \|\varphi u_{\varepsilon}\|_{L^{{p^0}'}(0,T;W^{1,p_{0}}_{0}(\Omega))}\leq c.
 \end{equation}

Note that $W^{1,p_{0}}_{0}(\Omega)\hookrightarrow L^{p_{0}}(\Omega)\hookrightarrow H^{-s}(\Omega)$, one can employ Aubin's compactness
theorem \cite{p8,p9} to derive that $\varphi u_{\varepsilon}\rightarrow \varphi u$ strongly in $L^{{p^0}'}(0,T;L^{p_{0}}(\Omega))$. Thus,
 $\varphi u_{\varepsilon}\rightarrow \varphi u$ a.e. in $Q_T$. In particular, due to the arbitrariness of $\varphi$, we have $u_{\varepsilon}\rightarrow
 u$ a.e. in $Q_T$.

In view of (\ref{eq2.4})-(\ref{eq2.7}), there exists  a function $u$ and an $k-$dimensional vector function $\overrightarrow \zeta   = ({\zeta_1}, \cdots
,{\zeta_k})$ such that
$$
\varepsilon |\nabla u_\varepsilon|^{p^{0}-2}\nabla u_\varepsilon\rightharpoonup 0\  \text{in}\ L^{\frac{p^{0}}{p^{0}-1}}(Q_T),
$$
$$
\left|  \zeta_{i_r}  \right| \in L^{\frac{p_{i_r}}{p_{i_r} - 1}}(Q_T), \ \ r=1,2, \cdots, k,
$$
$$
{u_{\varepsilon}} \rightharpoonup  u, \ \,
\text{weakly-star in} \ \, {L^{\infty}(Q_T)},
$$
$$
{u_{\varepsilon}} \rightharpoonup  u, \ \,
\ \, {L^{2}(Q_T)},
$$
$$
b_i(u_{\varepsilon},x,t)\rightarrow b_i(u,x,t)\ \text{a.e. in} \ Q_T,
$$
$$
c(x,t)u_{\varepsilon}\rightarrow c(x,t)u\ \text{a.e. in} \ Q_T,
$$
and
$$
a_{i_r}(x) \left| u_{\varepsilon x_{i_r}} \right|^{p_{i_r} - 2} u_{\varepsilon x_{i_r}} \rightharpoonup \zeta_{i_r} \
\text{in}\  {L^{\frac{p_{i_r}}{p_{i_r}-1}}}({Q_T}). $$

Now,  we will prove that
 \begin{equation}\label{eq2.10}
\sum_{r=1}^k\iint_{Q_T} a_{i_r}(x)\left| u_{x_{i_r}} \right|^{p_{i_r} - 2} u_{x_{i_r}}\varphi_{1x_{i_r}} dxdt
 = \sum_{r=1}^k\iint_{Q_T} \overrightarrow{\zeta_{i_r}}   \cdot \varphi_{1i_r} dxdt,
 \end{equation}
for any given function $\varphi_1  \in C_0^1 ({Q_T})$. In details,  we notice that for any function $\varphi  \in C_0^1 ({Q_T})$,
 \begin{equation}\label{eq2.11}
\begin{split}
&\iint_{Q_T} \left[\frac{\partial u_\varepsilon}{\partial t}\varphi+ \varepsilon|\nabla u_{\varepsilon}|^{p^{0}-2}\nabla u_{\varepsilon}\nabla \varphi +\sum_{r=1}^k a_{i_r}(x)| u_{\varepsilon x_{i_r}}|^{p_{i_r}-2}u_{\varepsilon x_{i_r}} \varphi_{x_{i_r}}\right.
\\
&\left. + \sum\limits_{i = 1}^N b_{i}(u_\varepsilon,x,t ) \varphi_{x_i}-c(x,t)u_\varepsilon\varphi \right]dxdt
\\
=&0.
\end{split}
\end{equation}
Let $\varepsilon \rightarrow 0$. Then
 \begin{equation}\label{eq2.12}
\iint_{Q_T} \left[\frac{\partial u}{\partial t}\varphi  +\sum_{r=1}^k\zeta_{i_r}\varphi_{x_{i_r}}  + \sum\limits_{i = 1}^N b_i(u,x,t) \varphi_{x_i}-c(x,t)u\varphi \right]dxdt = 0.
\end{equation}

Let $0 \leqslant \psi  \in C_0^\infty ({Q_T})$ and $\psi=1$ on $\text{supp}\varphi_1$, and $v \in {L^\infty }({Q_T}), a_{i_r}(x)\left|  v_{x_i}\right|^{p_{i_r}} \in {L^1}({Q_T})$. One has
 \begin{equation}\label{eq2.13}
\iint_{Q_T} \psi a_{i_r}(x) \left(\left| u_{\varepsilon x_{i_r}} \right|^{p_{i_r} - 2}u_{\varepsilon x_{i_r}} - \left|v_{x_{i_r}} \right|^{p_{i_r} - 2} v_{x_{i_r}}\right) (u_{\varepsilon x_{i_r}} -  v_{x_{i_r}})dxdt \geqslant 0.
\end{equation}

By choosing $\varphi  = \psi u_{\varepsilon}$ in (2.11),
 \begin{equation}\label{eq2.14}
\begin{split}
&\iint_{Q_T} \left[\frac{\partial u_\varepsilon}{\partial t}\psi u_{\varepsilon}
+\varepsilon|\nabla u_{\varepsilon}|^{p^{0}-2}\nabla u_{\varepsilon}\nabla (\psi u_{\varepsilon})+\sum_{r=1}^k a_{i_r}(x)|u_{\varepsilon x_{i_r}}|^{p_{i_r}-2}u_{\varepsilon x_{i_r}} (\psi u_{\varepsilon})_{x_{i_r}}\right.
\\
&\left. + \sum\limits_{i = 1}^N b_{i}(u_\varepsilon,x,t ) (\psi u_{\varepsilon})_{x_i}-c(x,t)u_\varepsilon(\psi u_{\varepsilon}) \right]dxdt
\\
=& 0.
\end{split}
\end{equation}

By (\ref{eq2.13})-(\ref{eq2.14}), we have
$$
\begin{gathered}
\frac{1}{2}\iint_{Q_T} \psi_tu_\varepsilon ^2dxdt-\varepsilon\iint_{Q_T}|\nabla u_{\varepsilon}|^{p^{0}-2}\nabla u_{\varepsilon}\nabla \psi \cdot u_{\varepsilon}dxdt\\
\begin{array}{*{20}{c}}
  {}
\end{array}
-\sum_{r=1}^k\iint_{Q_T}a_{i_r}(x)| u_{\varepsilon x_{i_r}}|^{p_{i_r}-2}u_{\varepsilon x_{i_r}}\psi_{x_{i_r}}u_{\varepsilon}dxdt\hfill \\
  \begin{array}{*{20}{c}}
  {}
\end{array}
 -\sum_{r=1}^k\iint_{Q_T}a_{i_r}(x)| v_{ x_{i_r}}|^{p_{i_r}-2}v_{ x_{i_r}}( u_{\varepsilon x_{i_r}}-v_{x_{i_r}})\psi dxdt\hfill \\
  \begin{array}{*{20}{c}}
  {}
\end{array}
\begin{array}{*{20}{c}}
  {}
\end{array}
 -\varepsilon\iint_{Q_T}|\nabla v|^{p^{0}-2}\nabla v (\nabla u_{\varepsilon}-\nabla v)\psi dxdt\hfill \\
  \begin{array}{*{20}{c}}
  {}
\end{array}
 -\sum_{r=1}^k\iint_{Q_T}a_{i_r}(x)| u_{\varepsilon x_{i_r}}|^{p_{i_r}-2}u_{\varepsilon x_{i_r}} v_{x_{i_r}}\psi dxdt\hfill \\
  \begin{array}{*{20}{c}}
  {}
\end{array}
\begin{array}{*{20}{c}}
  {}
\end{array}
 -\varepsilon\iint_{Q_T}| \nabla u_{\varepsilon}|^{p^{0}-2}\nabla u_{\varepsilon} \nabla v\psi dxdt\hfill \\
  \begin{array}{*{20}{c}}
  {}
\end{array}
  - \sum\limits_{i = 1}^N \iint_{Q_T} b_{i}(u_\varepsilon,x,t )(u_{\varepsilon x_i}\psi  + u_{\varepsilon }\psi _{x_i})dxdt
\hfill \\
  \begin{array}{*{20}{c}}
  {}
\end{array}
+\iint_{Q_T} c(x,t)u_{\varepsilon}^2\psi dxdt
\hfill \\
  \begin{array}{*{20}{c}}
  {}
\end{array}
  \geq0. \hfill\\
\end{gathered}
$$
Let $\varepsilon \rightarrow 0$. Then
$$
\begin{gathered}
  \frac{1}{2}\iint_{Q_T} \psi_{t}u^2dxdt - \sum_{r = 1}^k\iint_{Q_T} u\zeta_{i_r} \psi_{x_{i_r}} dxdt
\hfill \\
  \begin{array}{*{20}{c}}
  {}
\end{array}- \sum_{r= 1}^k\iint_{Q_T}a_{i_r}(x)|v_{x_{i_r}}|^{p_{i_r}-2}v_{x_{i_r}}(u_{x_{i_r}}-v_{x_{i_r}})dxdt- \sum_{r= 1}^k\iint_{{Q_T}} a_{i_r}(x)  \zeta_{x_{i_r}} v_{x_{i_r}}\psi dxdt\hfill \\
  \begin{array}{*{20}{c}}
  {}
\end{array}
  -\sum_{i = 1}^N \iint_{Q_T} b_{i}(u,x,t)(u_{x_i}\psi  + u\psi_{x_{i}})dxdt
+\iint_{Q_T} c(x,t)u^2\psi dxdt
\hfill \\
  \begin{array}{*{20}{c}}
  {}
\end{array}
 \geqslant 0. \hfill \\
\end{gathered}
$$
Let $\varphi=\psi u$ in (\ref{eq2.12}). We get
$$
\begin{gathered}
 \frac{1}{2}\iint_{Q_T} u^2\psi_{t}dxdt-\sum\limits_{r= 1}^k\iint_{Q_T} \psi \zeta_{i_r}u_{x_{i_r}}dxdt- \sum\limits_{r=1}^k\iint_{Q_T} u \zeta_{i_r} \psi_{x_{i_r}} dxdt
 \hfill \\
  \begin{array}{*{20}{c}}
  {}
\end{array}
 - \sum\limits_{i = 1}^N \iint_{Q_T} b_{i}(u,x,t)(u_{x_i}\psi  + u\psi _{x_i})dxdt+\iint_{Q_T} c(x,t)u^2\psi dxdt
  \hfill \\
  \begin{array}{*{20}{c}}
  {}
\end{array}
  = 0.\hfill\\
  \end{gathered}
 $$
Thus
$$
\sum_{r= 1}^k\iint_{{Q_T}} \psi \left(\zeta_{i_r} - a_{i_r}(x) \left| v_{x_{i_r}} \right|^{p_{i_r} - 2}v_{x_{i_r}}\right) ( u_{x_{i_r}} -  v_{x_{i_r}})dxdt \geqslant 0.
$$

Let $v=u- \lambda \varphi_1,\lambda>0$. Then
$$
\sum_{r= 1}^k\iint_{{Q_T}} \psi \left(\zeta_{i_r} - a_{i_r}(x) \left|( u- \lambda \varphi_1)_{x_{i_r}} \right|^{p_{i_r} - 2}\right) \varphi_{1x_{i_r}}dxdt \geqslant 0.
$$

If $\lambda\rightarrow0$, then
$$
\sum_{r=1}^k\iint_{{Q_T}} \psi \left(\zeta_{i_r} - a_{i_r}(x) \left| u_{x_{i_r}} \right|^{p_{i_r} - 2}u_{x_{i_r}}\right) \varphi_{1x_{i_r}}dxdt \geqslant 0.
$$

Moreover, if $\lambda<0$,  similarly we can get
$$
\sum_{r= 1}^k\iint_{{Q_T}} \psi \left(\zeta_{i_r} - a_{i_r}(x) \left| u_{x_{i_r}} \right|^{p_{i_r} - 2}u_{x_{i_r}}\right) \varphi_{1x_{i_r}}dxdt \leq 0.
$$
Thus
$$
\sum_{r= 1}^k\iint_{{Q_T}} \psi \left(\zeta_{i_r} - a_{i_r}(x) \left| u_{x_{i_r}} \right|^{p_{i_r} - 2}u_{x_{i_r}}\right) \varphi_{1x_{i_r}}dxdt = 0.
$$
Noticing that $\psi = 1$ on ${\text{supp}}\varphi_1$, then (\ref{eq2.10}) holds.

Actually, since the assumption (\ref{eq1.4}), (\ref{eq2.11}) is equivalent to
 \begin{equation*}
\sum_{i=1}^N\iint_{Q_T}a_{i}(x)|u_{x_{i}}|^{p_{i}-2}u_{x_{i}} \varphi_{x_{i}} dxdt
 = \sum_{i=1}^N\iint_{Q_T} \zeta_{i}\cdot\varphi_{i} dxdt
\end{equation*}
for any given function $\varphi  \in C_0^1 ({Q_T})$, in which $\zeta_{j_1}=\zeta_{j_2}=\cdots=\zeta_{j_l}=0$. Then we have proved the theorem.
 \end{proof}

\section{Stability under partial boundary condition}\noindent

For small $\eta>0$, let
\begin{equation}\label{eq3.1}
S_{\eta}(s)=\int_{0}^{s}h_{\eta}(\tau)d\tau,\
\ h_{\eta}(s)=\frac{2}{\eta}\left(1-\frac{\mid s\mid}{\eta
}\right)_{+}.
\end{equation}
Clearly,  $h_{\eta}(s)\in C(\mathbb{R})$, and
\begin{equation}\label{eq3.2}
h_{\eta}(s)\geq 0,\ \ \mid sh_{\eta}(s)\mid \leq 1,\ \mid S_{\eta
}(s)\mid \leq 1,\ \ \underset{\eta \rightarrow 0}{\lim}S_{\eta
}(s)=\text{sgn}s.
\end{equation}

If we denote $H_{\eta}(s)=\int_0^sS_{\eta}(s)ds$, then
\begin{equation}\label{eq3.3}
\lim_{\eta\rightarrow 0}S_{\eta}(s)=\text{sgn}(s),\ \ \lim_{\eta\rightarrow 0}H_{\eta}(s)=|s|,\ \ s\in (-\infty, +\infty),
\end{equation}
and
\begin{equation}\label{eq3.4}
\lim_{\eta\rightarrow 0}h_{\eta}(s)s= 0.
\end{equation}

\begin{proof}[Proof of Theorem \ref{thm1.4}]
Let $u(x,t)$ and $v(x,t)$ be two weak solutions of equation (\ref{eq1.1})
with the initial values $u(x,0)$ and $v(x,0)$ respectively, and with the partial homogeneous boundary value condition:
\begin{equation}\label{eq3.5}
u(x,t)=v(x,t)=0,\ (x,t)\in \Sigma_1\times [0, T).
\end{equation}

For a weak characteristic function of $\Omega$ defined as in Section 2, $\phi$,  we denote that
$$\Omega_{\eta}=\{x\in \Omega:\phi(x)>\eta\}$$
and define
 \begin{equation}\label{eq3.6}
\phi_{\eta}(x)=\left\{
\begin{array}{cc}
1, \  \ & {\rm if}\ \  x\in \Omega_{\eta},\\
\frac{\phi(x)}{\eta},\ \ & \ \ \ \ {\rm if}\  x\in\Omega\setminus \Omega_{\eta}.
\end{array}
\right.
\end{equation}
Then, $ \phi_{\eta x_i}=\frac{\phi_{x_i}(x)}{\eta}$ when $x\in\Omega\setminus \Omega_{\eta}$. In the other place, it is identically zero.

Then we can choose $\chi_{[\tau,s]}\phi_{\eta}S_{\eta}(u- v)$ as the test function,
we deduce that
\begin{equation}\label{eq3.7}
\begin{split}
  &\int_{\tau}^{s} \int_{{\Omega}} \phi_{\eta}S_{\eta}(u_{\varepsilon} - v_{\varepsilon})\frac{\partial (u - v)}{\partial t}dxdt \\
    &+ \sum_{r=1}^k\int_{\tau}^{s} \int_{\Omega} a_{i_r}(x)\left(| u_{x_{i_r}}|^{p_{i_r} - 2} u_{x_{i_r}} - |  v_{x_{i_r}}|^{p_{i_r}- 2} v_{x_{i_r}}\right)(u_{x_i} -
    v_{x_i})h_{\eta}(u-v)\phi_{\eta}(x)dxdt\\
     &+ \sum_{r=1}^k\int_{\tau}^{s} \int_{\Omega} a_{i_r}(x)\left(|u_{x_{i_r}}|^{p_{i_r} - 2}u_{x_{i_r}} -| v_{x_{i_r}}|^{p_{i_r}- 2}
     v_{x_{i_r}}\right)S_{\eta}(u-v)\phi_{\eta x_{i_r}}dxdt
\\
&+\sum_{i=1}^{N}\int_{\tau}^{s} \int_{\Omega}[b_i(u,x,t))-b_{i}(v,x,t)](u - v)_{x_i}\phi_{\eta}h_{\eta}(u-v) dxdt
\\
&+\sum_{i=1}^{N}\int_{\tau}^{s} \int_{\Omega}[b_i(u,x,t))-b_{i}(v,x,t)]\phi_{\eta x_i}S_{\eta}(u-v) dxdt
\\
&-\int_{\tau}^{s} \int_{\Omega}[c(x,t)u-c(x,t)v]\phi_{\eta}S_{\eta}(u - v)dxdt
\\
=&0.
\end{split}
\end{equation}

For the first term on the left hand side of (\ref{eq3.7}), following \cite[Lemma 3.1]{p5} we find
\begin{equation}\label{eq3.8}
\begin{split}
&\lim_{\eta\rightarrow 0}\int_{\tau}^{s}\int_\Omega \phi_{\eta}(x)S_{\eta}(u - v)\frac{\partial (u - v)}{\partial t}dxdt
\\
=&\int_{\Omega}|u-v|(x,s)dx-\int_{\Omega}|u-v|(x,\tau)dx.
\end{split}
\end{equation}
For the second term on the left hand side of (\ref{eq3.7}), it is easy to see that
\begin{equation}\label{eq3.9}
\int_{\Omega} a_{i_r}(x)\left(|u_{x_i}|^{p_{i_r} - 2}u_{x_i} - |v_{x_i}|^{p_{i_r} - 2} v_{x_i}\right) (u_{x_i} - v_{x_i})h_{\eta}(u-v)\phi_{\eta}(x)dx\geq 0.
\end{equation}

To evaluate the third term on the left hand side of (\ref{eq3.7}), by a straightforward calculation
we obtain
\begin{equation}\label{eeq3.10}
\begin{split}
&\left|\int_{\Omega} a_{i_r}(x)\left(|u_{x_{i_r}}|^{p_{i_r} - 2}u_{x_{i_r}} - | v_{x_{i_r}} |^{p_{i_r}- 2} v_{x_{i_r}}\right)S_{\eta}(u-v)\phi_{\eta
x_{i_r}}dx\right|
\\
=&\left|\int_{\Omega\setminus \Omega_{\eta}}a_{i_r}(x)\left(|u_{x_{i_r}}|^{p_{i_r} - 2}u_{x_{i_r}} - |v_{x_{i_r}}|^{p_{i_r}- 2}
v_{x_{i_r}}\right)S_{\eta}(u-v)\phi_{\eta x_{i_r}}dx\right|
\\
\leq& \int_{\Omega\setminus \Omega_{\eta}} a_{i_r}(x)\left(|u_{x_{i_r}}|^{p_{i_r} - 1}+ |v_{x_{i_r}}|^{p_{i_r}- 1}\right)|S_{\eta}(u-v)\phi_{\eta
x_{i_r}}|dx
\\
\leq& \int_{\Omega\setminus \Omega_{\eta}} \left[\frac{1}{\eta}a_{i_r}(x)\phi(x)\right]^{\frac{p_{i_r}-1}{p_{i_r}}}\left(|u_{x_{i_r}}|^{p_{i_r} - 1}+ |
v_{x_{i_r}}|^{p_{i_r}- 1}\right)
\\
&\cdot (a_{i_r}(x))^{\frac{1}{p_{i_r}}}\left|S_{\eta}(u-v)\frac{\left(\frac{1}{\eta}\right)^{\frac{1}{p_{i_r}}}[\phi(x)]_{x_{i_r}}}{[\phi(x)
]^{\frac{p_{i_r}-1}{p_{i_r}}}}\right|dx
 \end{split}
\end{equation}
\begin{equation*}\label{eeq3.101}
\begin{split}
\leq& \left(\int_{\Omega\setminus \Omega_{\eta}}\frac{1}{\eta}\phi(x) a_{i_r}(x) \left(|u_{x_{i_r}}|^{p_{i_r}}+ |v_{x_{i_r}}
|^{p_{i_r}}\right)dx\right)^{\frac{1}{q_{i_r}}}
\\
&\cdot\left(\int_{\Omega\setminus \Omega_{\eta}} \frac{1}{\eta}a_{i_r}(x)|S_{\eta}(u-v)|^{p_{i_r}} \frac{|[\phi(x)]_{x_{i_r}}|^{p_{i_r}}}{[\phi(x)
]^{p_{i_r}-1}}dx\right)^{\frac{1}{p_{i_r}}}
\\
\leq& c\left(\int_{\Omega\setminus \Omega_{\eta}}a_{i_r}(x) \left(|u_{x_{i_r}}|^{p_{i_r}}+| v_{x_{i_r}}|^{p_{i_r}}\right)dx\right)^{\frac{1}{q_{i_r}}}
\\
&\cdot\left(\frac{1}{\eta}\int_{\Omega\setminus \Omega_{\eta}}|S_{\eta}(u-v)|^{p_{i_r}} \frac{|[\phi(x)]_{x_{i_r}}|^{p_{i_r}}}{[\phi(x)
]^{p_{i_r}-1}}dx\right)^{\frac{1}{p_{i_r}}},
\end{split}
\end{equation*}
where  $q_{i_r}=\frac{p_{i_r}}{p_{i_r}-1}$.

Denote
$$
\Omega_{\eta1}=\{x\in\Omega\setminus \Omega_{\eta}:\text{dist}(x, \Sigma_2)>\text{dist}(x, \Sigma_1)\},
$$
$$
\Omega_{\eta2}=\{x\in\Omega\setminus \Omega_{\eta}:\text{dist}(x, \Sigma_2)\leq \text{dist}(x, \Sigma_1)\}.
$$
Then we have
\begin{equation}\label{eeq3.11}
\begin{split}
& \frac{1}{\eta}\int_{\Omega\setminus \Omega_{\eta}}|S_{\eta}(u-v)|^{p_{i_r}}|\frac{|[\phi(x)]_{x_{i_r}}|^{p_{i_r}}}{[\phi(x)]^{p_{i_r}-1}}dx\\
& \leq \frac{1}{\eta}\int_{\Omega_{\eta1}}|S_{\eta}(u-v)|^{p_{i_r}} \frac{|[\phi(x)]_{x_{i_r}}|^{p_{i_r}}}{[\phi(x)]^{p_{i_r}-1}}dx\\
& +\frac{1}{\eta}\int_{\Omega_{\eta2}} |S_{\eta}(u-v)|^{p_{i_r}} \frac{|[\phi(x)]_{x_{i_r}}|^{p_{i_r}}}{[\phi(x)]^{p_{i_r}-1}}dx.
\end{split}
\end{equation}

In consideration of  (\ref{eq1.3}) and (\ref{eq1.4}), we have
\begin{equation}\label{eeq3.12}
\begin{split}
&\lim_{\eta\rightarrow 0}\frac{1}{\eta}\int_{\Omega_{\eta1}} |S_{\eta}(u-v)|^{p_{i_r}} \frac{|[\phi(x)]_{x_{i_r}}|^{p_{i_r}}}{[\phi(x)]^{p_{i_r}-1}}dx
\\
=&\int_{\Sigma_1}\text{sign}(u-v)\frac{|[\phi(x)]_{x_{i_r}}|^{p_{i_r}}}{[\phi(x)]^{p_{i_r}-1}}d\Sigma\\
=&0.
\end{split}
\end{equation}

Moreover, by using the identity
$$
\sum_{r=1}^k\frac{|[\phi(x)]_{x_{i_r}}|^{p_{i_r}}}{[\phi(x)]^{p_{i_r(x)}-1}}=0,\ x\in\Sigma_2,
$$
we derive that
\begin{equation}\label{eeq3.13}
\begin{split}
& \lim_{\eta\rightarrow \infty}\sum_{r=1}^k\frac{1}{\eta}\int_{\Omega_{\eta2}} |S_{\eta}(u-v)|^{p_{i_r}}
\frac{|[\phi(x)]_{x_{i_r}}|^{p_{i_r}}}{[\phi(x)]^{p_{i_r}-1}}dx\\
 \leq&  \lim_{\eta\rightarrow \infty}\frac{1}{\eta}\sum_{r=1}^k\int_{\Omega_{\eta2}} \frac{|[\phi(x)]_{x_{i_r}}|^{p_{i_r}}}{[\phi(x)]^{p_{i_r}-1}}dx\\
=& \int_{\Sigma_2}\sum_{r=1}^k\frac{|(\phi(x))_{x_{i_r}}|^{p_{i_r}}}{[\phi(x)]^{p_{i_r}-1}}d\Sigma \\
=&0.
\end{split}
\end{equation}

From  (\ref{eeq3.10})-(\ref{eeq3.13}), we obtain
\begin{equation}\label{eq3.14}
\lim_{\eta\rightarrow 0}\left|\int_{\Omega} a_{i_r}(x)\left(|u_{x_{i_r}}|^{p_{i_r} - 2}u_{x_{i_r}}
- |v_{x_{i_r}}|^{p_{i_r}- 2} v_{x_{i_r}}\right)S_{\eta}(u-v)\phi_{\eta x_{i_r}}dx\right|=0.
\end{equation}

To evaluate the fourth term in (\ref{eq3.7}), in view of condition (\ref{eq1.8}), it follows H\"{o}lder's inequality that
\begin{equation*}
\begin{split}
&\left|\int_{\Omega}[b_{i_r}(u,x,t))-b_{i_r}(v,x,t)](u - v)_{x_{i_r}}\phi_{\eta}h_{\eta}(u-v) dx\right|
\\
\leq& c\int_{\Omega}\left|a_{i_r}^{\frac{1}{p_{i_r}}}(u - v)_{x_{i_r}}\phi_{\eta}(u-v)h_{\eta}(u-v)\right|dx
\\
\leq& c\left(\int_{\Omega}
a_{i_r}(x)(|u_{x_{i_r}}|^{p_{i_r}}+|v_{x_{i_r}}|^{p_{i_{i_r}}})dx\right)^{\frac{1}{p_{i_r}}}\left(\int_{\Omega}|(u-v)
h_{\eta}(u-v)|^{q_{i_r}}dx\right)^{\frac{1}{q_{i_r}}},
\end{split}
\end{equation*}
where $q_{i_r}=\frac{p_{i_r}}{p_{i_r}-1}$. For $j_s$, $s=1,2,\cdots l$,
\begin{equation*}
\begin{split}
&\left|\int_{\Omega}[b_{j_s}(u,x,t))-b_{i}(v,x,t)](u - v)_{x_i}\phi_{\eta}h_{\eta}(u-v) dx\right|
\\
\leq& c\int_{\Omega}\left|a_{i}^{\frac{1}{p_{i_r}}}(u - v)_{x_i}\phi_{\eta}(u-v)h_{\eta}(u-v)\right|dx
\\
\leq& c\left(\int_{\Omega}
a_{i}(x)(|u_{x_i}|^{p_{i_r}}+|v_{x_i}|^{p_{i_r}})dx\right)^{\frac{1}{p_{i_r}}}\left(\int_{\Omega}|(u-v)h_{\eta}(u-v)|^{q_i}dx\right)^{\frac{1}{q_i}},
\end{split}
\end{equation*}
By (\ref{eq3.2}),  we have
\begin{equation}\label{eq3.16}
\lim_{\eta\rightarrow 0}\int_{\tau}^{s} \int_{\Omega}[b_i(u,x,t)-b_{i}(v,x,t)](u - v)_{x_i}\phi_{\eta}h_{\eta}(u-v) dxdt=0.
\end{equation}

For the fifth term in (\ref{eq3.7}), using condition (\ref{eq1.8}) again leads to
\begin{equation}\label{eq3.17}
\begin{split}
&\lim_{\eta\rightarrow 0}\sum_{i=1}^N\left|\int_{{\Omega}}[b_{i}(u,x,t)-b_i(v,x,t)]\phi_{\eta x_i}S_{\eta}(u - v)dx\right|
\\
=&\lim_{\eta\rightarrow 0}\sum_{i=1}^N\left|\int_{\Omega\setminus\Omega_{\eta}}[b_{i}(u,x,t)-b_i(v,x,t)]\phi_{\eta x_i}S_{\eta}(u - v)dx\right|
\\
\leq& \lim_{\eta\rightarrow 0}\sum_{i=1}^N\frac{1}{\eta}\int_{\Omega\setminus\Omega_{\eta}}a_{i}^{\frac{1}{p_{i_r}}}|\phi_{x_i}(x)||S_{\eta}(u - v)(u-v)|dx
\\
\leq&\lim_{\eta\rightarrow 0}\sum_{r=1}^k\frac{1}{\eta}\int_{\Omega\setminus\Omega_{\eta}}a_{i_r}^{\frac{1}{p_{i_r}}}|\phi_{x_{i_r}}(x)||S_{\eta}(u -
v)(u-v)|dx.
\end{split}
\end{equation}

By the partial homogeneous boundary condition (\ref{eq1.3}) with the expression (\ref{eq1.4}), we have
\begin{equation}\label{eq3.18}
\begin{split}
&\lim_{\eta\rightarrow 0}\sum_{r=1}^k\frac{1}{\eta}\int_{\Omega\setminus\Omega_{\eta}}a_{i_r}^{\frac{1}{p_{i_r}}}|\phi_{x_{i_r}}(x)||S_{\eta}(u -
v)(u-v)|dx
\\
\leq& \lim_{\eta\rightarrow 0}\sum_{r=1}^k\left(\frac{1}{\eta}\int_{\Omega\setminus\Omega_{\eta}}\frac{|\phi_{x_{i_r}}(x)|^{p_{i_r}}}{|\phi
(x)|^{p_{i_r}-1}}|u-v|^{p_{i_r}}dx\right)^{\frac{1}{p_{i_r}}}
\\
&\cdot\left[\frac{1}{\eta}\int_{\Omega\setminus\Omega_{\eta}}\left(a_{i_r}|\phi
(x)|^{\frac{p_{i_r}-1}{p_{i_r}}}\right)^{\frac{p_{i_r}}{p_{i_r}-1}}|S_{\eta}(u-v)|^{\frac{p_{i_r}-1}{p_{i_r}}}dx\right]^{\frac{p_{i_r}-1}{p_{i_r}}}
\\
\leq& c\lim_{\eta\rightarrow 0}\sum_{r=1}^k\left(\frac{1}{\eta}\int_{\Omega\setminus\Omega_{\eta}}\frac{|\phi_{x_{i_r}}(x)|^{p_{i_r}}}{|(\phi
(x))|^{p_{i_r}-1}}|u-v|^{p_{i_r}}dx\right)^{\frac{1}{p_{i_r}}}
\\
\leq&c\left(\int_{\Sigma_1}\sum_{r=1}^k|u-v|^{p_{i_r}}d\Sigma\right)^{\frac{1}{p_{i_r}}}
\\
&+c\left(\int_{\Sigma_2}\sum_{r=1}^k\frac{|\phi_{x_{i_r}}(x)|^{p_{i_r}}}{|\phi(x)|^{p_{i_r}-1}}d\Sigma\right)^{\frac{1}{p_{i_r}}}
\\
=& 0.
\end{split}
\end{equation}

In accordance with (\ref{eq3.17})-(\ref{eq3.18}), we derive that
\begin{equation}\label{eq3.20}
\begin{split}
&\lim_{\eta\rightarrow 0}\int_{\tau}^{s} \int_{\Omega}[b_i(u,x,t))-b_{i}(v,x,t)]\phi_{\eta x_i}S_{\eta}(u-v) dxdt
\\
\leq& c\left(\int_{\tau}^{s}\int_{\Omega}|u-v|dxdt\right)^{\frac{p_{i_r}-1}{p_{i_r}}}.
\end{split}
\end{equation}

By combining (\ref{eq3.8})-(\ref{eq3.9}),  (\ref{eq3.14})-(\ref{eq3.16}) and
(\ref{eq3.20}), letting $\eta\rightarrow 0$  in (\ref{eq3.7}) leads to
\begin{equation}\label{eq3.21}
\int_\Omega| u(x,s) - v(x,s)|dx  \leqslant \int_\Omega | u(x,\tau) - v(x,\tau)
|dx+c\sum_{i=1}^N\left(\int_{\tau}^{s}\int_{\Omega}|u-v|dxdt\right)^{\frac{p_{i_r}-1}{p_{i_r}}}.
\end{equation}

By the Gronwall inequality, we easily get
$$
\int_\Omega ^{} \left| u(x,s) - v(x,s) \right|dx  \leqslant c\int_\Omega ^{} \left| {u(x,\tau)} - {v(x,\tau)} \right|dx.
$$
then by the arbitrary of $\tau$,
$$
\int_\Omega ^{} \left| u(x,s) - v(x,s) \right|dx  \leqslant c\int_\Omega ^{} \left| {u_0}(x) - {v_0}(x) \right|dx.
$$
\end{proof}

\section{Blow-up in finite time}

In this section, it is assumed that $a_{i_r}=1, r=1,2,\cdots k$ and  $f(x,t,u,\nabla u)=f(u)$. We will prove Theorem \ref{thm4-1} by a similar method as that in \cite{p14}.

Let $u_0\in L^\infty(\Omega)\cap W_0^{1,p^{0}}(\Omega)$ and  $f(u)\in C^1(\mathbb{R})$ and consider the following initial-boundary value problem
\begin{equation}\label{eq5.1}
u_{\varepsilon t} - \varepsilon\text{div}\left(|\nabla u_{\varepsilon}|^{p^{0}-2}\nabla u_{\varepsilon} \right)
+\sum_{r=1}^{k}\left(\left|  {u_{\varepsilon x_{i_r}}} \right|^{p_{i_r} - 2}{u_{\varepsilon x_{i_r}}}\right)_{x_{i_r}} \\
-f(u_{\varepsilon})=0,\ \, (x,t)\in {Q_T},
\end{equation}
\begin{equation}\label{eq5.2}
u_{\varepsilon}(x,0) = {u_{0\varepsilon}}(x),\ \ x\in\Omega,
\end{equation}
\begin{equation}\label{eq5.3}
u_{\varepsilon}(x,t) = 0,\ \ (x,t) \in \partial \Omega  \times (0,T),
\end{equation}
where
$u_{0\varepsilon}\in C_0^\infty(\Omega)$, such that $\|u_{0\varepsilon}\|_{L^\infty(\Omega)}\leq\|u_0\|_{L^\infty(\Omega)}$, $\|u_{0\varepsilon x_i}\|_{L^{p^{0}}(\Omega)}\leq c\|u_{0x_i}\|_{L^{p^{0}}(\Omega)}$, $i=1,2,\cdots, N$, and
$$u_{0\varepsilon}\to u_0 \ \text{in}\, W_0^{1,p^{0}}(\Omega).$$
Since  $f(u)\in C^1(\mathbb{R})$, this initial-boundary value problem has a local classical solution $u_{\varepsilon}$ \cite{F1}. By letting $\varepsilon \rightarrow 0$, the related weakly convergent theorems yield that the initial-boundary value problem (\ref{eq1.10})-(\ref{eq1.12}) has a unique local solution $u\in L^{\infty}(Q_{T_1})$ \cite{p14}, where $Q_{T_1}=(0,T_1)\times\Omega$ and $T_1$ is a data depending on $p_{i_r}, r=1,2,\cdots, k$ and $u_0$.

\begin{lemma}\label{lem4-1}
Let $u_0(x)\in L^{\infty}(\Omega)\bigcap L^{p^{0}}(\Omega)$. If $u\in L^{\infty}(Q_T)$ is a weak solution of the initial-boundary value problem (\ref{eq1.10})-(\ref{eq1.12}), then we have

$\mathrm{(1)}$ There is
$$u_t\in L^2(Q_T), (u^2)_t\in L^2(Q_T).$$

$\mathrm{(2)}$  There is
\begin{equation*}
\begin{split}
&\frac{1}{2}\int_0^t\int_\Omega u^2_tdxds=\frac{1}{2}\int_\Omega\left( u^2(x,t)-u_0^2(x)\right)dx\\
=&\int_0^t\int_\Omega\left[-\sum_{r=1}^k|u_{x_{i_r}}|^{p_{i_{r}}}+uf(u)\right]dxds.
\end{split}
\end{equation*}
$\mathrm{(3)}$  There is
\begin{equation*}
\begin{split}
&\int_0^t\int_\Omega u_t^2dxds\leq-\int_\Omega\sum_{r=1}^k\frac{1}{p_{i_r}}\left(|u_{x_{i_r}}(x,t)|^{p_{i_r}}-|u_{0x_{i_r}}|^{p_{i_r}}\right)dx\\
\\
&+\int_\Omega\left( F(u)-F(u_0)\right)dx.
\end{split}
\end{equation*}
\end{lemma}

\begin{proof}Let $u_{\varepsilon}$ be the solutions of initial-boundary value problem (\ref{eq5.1})-(\ref{eq5.3}). Then, by the uniqueness of weak solution to the initial-boundary value problem (\ref{eq1.10})-(\ref{eq1.12}), there holds
$$u=\lim_{n\rightarrow \infty}u_{\varepsilon}.$$

Multiplying (\ref{eq5.1}) by $u_{\varepsilon t}$ and integrating over $Q_t=\Omega\times (0,t)$,  we obtain
\begin{equation}\label{4.200}
\begin{split}
&\iint_{Q_t}u_{\varepsilon t}^2dxdt+ \frac{\varepsilon}{2}\sum_{i=1}^N\iint_{Q_t}\frac{d}{ds}\int_0^{|u_{\varepsilon x_i}|^2}s^{(p^{0}-2)/2}dsdxdt
\\
&+\frac{1}{2}\sum_{r=1}^k\iint_{Q_t}\frac{d}{ds}\int_0^{|u_{\varepsilon x_{i_r}}|^2}s^{(p_{i_r}-2)/2}dsdxdt
\\
=&\iint_{Q_t}f(u_{\varepsilon})u_{\varepsilon t}dxdt.
\end{split}
\end{equation}
By the Young inequality, from (\ref{4.200}), we easily deduce that
\begin{equation}\label{4.3}
\begin{split}
&\iint_{Q_t}u_{\varepsilon t}^2dxdt+\sum_{r=1}^k\int_\Omega|u_{\varepsilon x_{i_r}}(x,t)|^{p_{i_r}}dx\\
\leq &c\left\{\int_\Omega |\nabla u_{0}|^{p_0}dx+\iint_{Q_t}f^2(u_{\varepsilon})dxdt\right\},\ t\in(0,T),
\end{split}
\end{equation}
and so
$$\iint_{Q_t}u_{\varepsilon t}^2dxdt\leq c.$$

Letting $\varepsilon \rightarrow 0$ and choosing $\psi=u$ as a test function, we have
\begin{equation*}
\frac{1}{2}\int_0^t\int_\Omega u^2_tdxdt=\frac{1}{2}\int_\Omega\left( u^2(x,t)-u_0^2(x)\right)dx=\int_0^t\int_\Omega\left[-\sum_{r=1}^k|u_{x_{i_r}}|^{p_{i_r}}+uf(u)\right]dxdt.
\end{equation*}
Now, it remains to prove (3) of Lemma \ref{lem4-1}. From (\ref{4.2}), we have
\begin{equation}\label{4.4}
\begin{split}
&\int_0^t\int_\Omega u_{\varepsilon t}^2dxds=-\frac{\varepsilon}{2}\sum_{i=1}^N\int_\Omega\int_0^{|u_{\varepsilon x_i}|^2} s^{(p^{0}-2)/2}dsdx\Big|_0^t
\\
&-\frac{1}{2}\sum_{r=1}^k\int_\Omega\int_0^{|u_{\varepsilon x_{i_r}}|^2}s^{(p_i-2)/2}dsdx\Big|_0^t+\int_\Omega F(u_{\varepsilon})dx\Big|_0^t.
\end{split}
\end{equation}
By (\ref{4.3}) and the uniqueness, we obtain
\begin{eqnarray*}
&u_{\varepsilon}(x,t)\to u(x,t)&\ \text{in}\,L^2(\Omega);\\
&u_{\varepsilon t}\rightharpoonup u_t &\ \text{in}\,L^2(Q_T);\\
&u_{\varepsilon x_{i_r}}(x,t)\rightharpoonup  u_{i_r}(x,t) &\ \text{in}\, L^1(0,T; L^{p_i}(\Omega)).
\end{eqnarray*}

At last, by letting $\varepsilon\to 0$ in (\ref{4.4}), using the lower semicontinuity of the norm with respect to weak convergence, since $p_{0}\geq 2$, inequality (3) of Lemma \ref{lem4-1} follows naturally.
\end{proof}

\begin{lemma}\label{le4-2}
 Let $f(u)\in C^1(\mathbb{R})$ satisfy (H). Then for any solution $u\in L^\infty(Q_T)$ of (\ref{eq1.10})-(\ref{eq1.12}), there holds
\begin{equation}\label{4.1}
\int_\Omega F(u_0)dx\leq \int_\Omega\sum_{r=1}^k\frac{q}{p_{i_r}}|u_{0x_{i_r}}|^{p_{i_r}}dx+\frac{2(q-1)}{q}\frac{2}{T(q-2)^2}\int_\Omega u_0^2dx.
\end{equation}
\end{lemma}
\begin{proof}We define two constants
$$B=\frac{2}{T(q-2)^2}\int_\Omega u_0^2dx,\ t_0=\frac{T}{2}(q-2),
$$
and let
\begin{equation}\label{4.2}
H(t)=\int_0^t\int_\Omega\frac{1}{2}u^2dxds+(T-t)\int_\Omega\frac{1}{2}u_0^2dx+B(t+t_0)^2.
\end{equation}
Then
\begin{equation*}
\begin{split}
&H'(t)=\frac{1}{2}\int_\Omega u^2dx-\frac{1}{2}\int_\Omega u_0^2dx+2B(t+t_0)\\
=&\int_0^t\int_\Omega\left[-\sum_{r=1}^k|u_{x_{i_r}}|^{p_{i_r}}+uf(u)\right]dxds+2B(t+t_0),
\end{split}
\end{equation*}
\begin{equation*}
\frac{d^2}{dt^2}H(t)=\int_\Omega\left[-\sum_{r=1}^k|u_{x_{i_r}}|^{p_{i_r}}+uf(u)\right]dx+2B.\end{equation*}
The H\"older inequality yields
\begin{equation*}
\begin{split}
&\left|\frac{1}{2}\left(\int_\Omega u^2dx-\int_\Omega u_0^2dx\right)\right|
\\
=&\frac{1}{2}\left|\int_0^t\int_\Omega(u^2)_tdxds\right|
\\
\leq&\left(\int_0^t\int_\Omega u^2dxds\right)^{1/2}\left(\int_0^t\int_\Omega u_t^2dxds\right)^{1/2}.
\end{split}
\end{equation*}
By the Cauchy inequality, the definition of $H$ yields that
\begin{equation*}
\begin{split}
(H'(t))^2&\leq\left(\int_0^t\int_\Omega u^2dxds\right)\left(\int_0^t\int_\Omega u_t^2dxds\right)+4B^2(t+t_0)^2\\
&\quad+4\beta(t+t_0)\left(\int_0^t\int_\Omega u^2dxds\right)^{1/2}\left(\int_0^t\int_\Omega u_t^2dxds\right)^{1/2}\\
&\leq2\left( \int_0^t\int_\Omega u_t^2dxds\right)\left(\int_0^t\int_\Omega\frac{1}{2} u^2dxds\right)+4B^2(t+t_0)^2\\
&\quad+2\int_0^t\int_\Omega u_t^2dxds\left[(T-t)\int_\Omega\frac{1}{2} u_0^2dx+B(t+t_0)^2\right]\\
&\quad+4B^2(t+t_0)^2\int_0^t\int_\Omega\frac{1}{2} u^2dxds\left\{(T-t)\int_\Omega\frac{1}{2} u_0^2dx+B(t+t_0)^2\right\}^{-1}\\
&\leq H(t)\left( 2\int_0^t\int_\Omega u_t^2dxds+4B\right).
\end{split}
\end{equation*}
Then, by condition (\ref{eq1.13}) and Lemma \ref{lem4-1}, we have
\begin{equation}\label{4.5}
\begin{split}
&H(t)\frac{d^2}{dt^2}H(t)-\frac{q}{2}(H'(t))^2\\
\geq& H(t)\left[\int_\Omega\left(-\sum_{r=1}^k|u_{x_{i_r}}|^{p_{i_r}}+uf(u)\right)dx+2B-q\int_0^t\int_\Omega u_t^2
dxds-2qB\right]\\
\geq& H(t)\left[ q\int_\Omega F(u_0)dx-\int_\Omega\sum_{r=1}^k\frac{q}{p_{i_r}}|u_{0x_{i_r}}|^{p_{i_r}}dx-2B(q-1)\right.
\\
&\left.+\int_\Omega\left( uf(u)-qF(u)\right)dx\right].
\end{split}
\end{equation}
Since $\frac{F(u)}{u^{q}}$ is nondecreasing on $\mathbb{R}^+$, clearly,
$$\frac{d}{du}\left(\frac{F(u)}{u^{q}}\right)\geq 0,\ \text{for}\ u\geq0,$$
and we have
\begin{equation}\label{4.6}
uf(u)-qF(u)\geq 0.
\end{equation}

 Since $f(u)$ is an odd function implies $F(u)$ is an even function, then there is the same conclusion as (\ref{eq4.6}) for $u<0$. Now, if (\ref{4.1}) is not true, the definition of $B$ yields that
$$q\int_\Omega F(u_0)dx>\int_\Omega\sum_{r=1}^k\frac{q}{p_{i_r}}|u_{0x_{i_r}}|^{p_{i_r}}dx+2B(q-1).$$
Moreover,  since $H(t)\geq 0$ for $t\in (0,T)$, we derive from (\ref{4.5}), (\ref{4.6}) that
$$H(t)\frac{d^2}{dt^2}H(t)-\frac{q}{2}(H'(t))^2\geq 0,\ \text{for}\ t\in(0,T),$$
which implies
$$\frac{d^2}{dt^2}\left( H^{-\frac{q}{2}+1}(t)\right)\leq 0,\ t\in [0,T].$$
At the end, by that
$$H^{-\frac{q}{2}+1}(0)>0,\ \text{and}\ \left( H^{-\frac{q}{2}+1}\right)'(0)<0,$$
we have
$$H^{-\frac{q}{2}+1}(t_1)=0,\ \text{for some}\, t_1\in\left( 0,\frac{-H^{-\frac{q}{2}+1}(0)}{\left( H^{-\frac{r}{2}+1}\right)'(0)}\right),$$
where
$$\frac{-H^{-\frac{q}{2}+1}(0)}{\left( H^{-\frac{q}{2}+1}\right)'(0)}=\frac{T\int_\Omega\frac{1}{2}u_0^2dx}{(q-2)B t_0}\leq T.$$
Then, $t_1\leq T$ and
$$\lim\limits_{t\to t_1^-}H(t)=\infty.$$
It contradicts (\ref{4.2}) and the lemma follows naturally.
\end{proof}

Let us use a similar method as \cite[Theorem 2.1]{p14} to prove Theorem \ref{thm4-1} by Lemma \ref{le4-2}.

\begin{proof}[Proof of Theorem \ref{thm4-1}]
Let $u$ be the unique continuous solution of (\ref{eq1.10})-(\ref{eq1.12}) and define $t_1=\sup\{\tau\in(0,T]:u\in L^{\infty}(Q_\tau)\}$. If $t_1<T$ and
$$\|u(\cdot,t)\|_{L^\infty(\Omega)}<M<\infty,\ \text{for}\ t\leq t_1,$$
we introduce the renormalized function $f_M(u)=f(u)$ if $|u|\leq M+1$, $f_M=\pm f(M+1)$ if $\pm u>M+1$, and consider the renormalized problem
\begin{equation}\label{4.8}
w_t=\sum_{r=1}^k\frac{\partial}{\partial x_{i_r}}\left( |u_{x_{i_r}}|^{p_{i_r}-2}w_{x_{i_r}}\right)+f_M(w),
\end{equation}
\begin{equation}\label{4.9}
w(x,0)=u_0(x),\ \text{on}\,\,\Omega,
\end{equation}
\begin{equation}\label{4.10}
w(x,t)=0,\ x\in\partial\Omega.
\end{equation}
 Since $f$ is local Lipschitz continuous and $f_M$ is bounded by $M$, by similar as the proof of Theorem \ref{thm1.3}, we can show that there is a unique solution $w\in L^\infty(Q_T)$ of the initial boundary value problem (\ref{4.8})--(\ref{4.10}). Then $w=u$ on $(0,t_1]$. Since $|u|\leq M$ on $(0,t_1]$, we know $|w|\leq M+1$ for $t\leq t_1+\varepsilon$ for some $\varepsilon>0$. It follows that $w$ is a solution of (\ref{eq1.10})--(\ref{eq1.12}) on $Q_{t_1+\varepsilon}$ and this contradicts the definition of $t_1$. If $t_1=T$, $\|u(\cdot,t)\|_{L^\infty(\Omega)}\leq M$ for $t\leq T$, then there is a bounded solution to the initial boundary value problem(\ref{eq1.10})--(\ref{eq1.12}) on $Q_T$, Lemma \ref{le4-2} yields the estimate (\ref{4.1}), which contradicts the assumption (\ref{eq4.6}). Thus, we know
 \begin{equation}\label{4.11}
\varlimsup\limits_{t\to t_1}\left\|u(\cdot,t)\right\|_{L^\infty(\Omega)}=\infty.
\end{equation}

Meanwhile, if there is $t_n\rightarrow t_1$ and $M<\infty$ such that
$$\|u(\cdot,t_n)\|_{L^\infty(\Omega)}\leq M,$$
then by comparing with the O.D.E $V'=f(V)$, there is $h>0$ such that
$$\|u(\cdot,s)\|_{L^\infty(\Omega)}\leq 2M,\ \text{for}\ s\in[t_n,t_n+h],$$
it implies that
$$\varlimsup\limits_{t\rightarrow t_1}\|u(\cdot,t)\|_{L^\infty(\Omega)}<\infty,$$
which contradicts (\ref{4.11}). Then we obtain (\ref{4.7}) and the proof of Theorem \ref{thm4-1} is accomplished.
\end{proof}

\section{Conclusion}

In summary, this paper addresses the profound degeneracy and boundary-behavior complexities inherent in anisotropic ultra-parabolic equations. Building on the aforementioned application contexts-such as edge-preserving image smoothing, seismic data enhancement, virus diffusion in anisotropic tissues, and pollutant transport in stratified media-we introduce a partial boundary value condition and a generalized trace framework to circumvent the analytical difficulties posed by varying diffusion exponents $p_i$.

Our main results can be directly interpreted in these applied settings:

Theorem \ref{thm1.3} establishes the global existence of weak solutions under mild assumptions on initial data, providing a rigorous mathematical foundation for simulating phenomena like anisotropic viral propagation or image filtering with strong directional diffusion. The result assures that, despite the strong degeneracy, well-posed models can be constructed for real-world simulations.

Theorem \ref{thm1.4} delivers a stability criterion under the partial boundary condition. In practical terms, this implies that numerical schemes for medical image reconstruction or geophysical imaging-which rely on anisotropic diffusion-remain stable even when boundary information is only partially available (e.g., when sensors cover only a subset of the domain's surface). The theorem thus supports the robustness of computational models in incomplete-data scenarios.

Theorem \ref{thm4-1} derives a finite-time blow-up criterion for solutions when the nonlinear term acts purely as a source. For biological diffusion models or reaction-diffusion systems in porous media, this offers a predictive tool to identify parameter regimes where concentrations may become singular in finite time-a critical insight for avoiding unrealistic simulations in, say, virus-spread forecasting or contaminant-transport risk assessment.

Collectively, these theorems not only advance the pure theory of anisotropic degenerate parabolic equations, but also provide concrete mathematical tools for tackling central challenges in the applied fields highlighted above: handling incomplete boundary data, ensuring solution stability in anisotropic environments, and predicting catastrophic blow-up events in nonlinear transport processes, such as the key application areas 1-5 in the introduction.

\section*{Data Availability declaration} There is not any data in this paper.

\section*{Funding:} The paper is supported by Natural Science
Foundation of Fujian Province (No.2022J011242), China.

\end{document}